\documentclass[pdflatex,sn-mathphys-num]{sn-jnl}

\usepackage{graphicx}%
\usepackage{multirow}%
\usepackage{amsmath,amssymb,amsfonts}%
\usepackage{amsthm}%
\usepackage{mathrsfs}%
\usepackage[title]{appendix}%
\usepackage{xcolor}%
\usepackage{textcomp}%
\usepackage{manyfoot}%
\usepackage{booktabs}%
\usepackage{algorithm}%
\usepackage{algorithmicx}%
\usepackage{algpseudocode}%
\usepackage{listings}%
\usepackage{bm}%

\theoremstyle{thmstyleone}%
\newtheorem{theorem}{Theorem}[section]%
\newtheorem{proposition}[theorem]{Proposition}%
\newtheorem{corollary}[theorem]{Corollary}%

\theoremstyle{thmstyletwo}%

\theoremstyle{thmstylethree}%

\begin{document}

\title[Error control for von Neumann entropy]{Error control technique of quadrature-based algorithms for von Neumann entropy}

\author*[1]{\fnm{Motohiro} \sur{Otsuka}}\email{m-otsuka@na.nuap.nagoya-u.ac.jp}

\author[1]{\fnm{Tomohiro} \sur{Sogabe}}\email{sogabe@na.nuap.nagoya-u.ac.jp}

\author[1]{\fnm{Kota} \sur{Takeda}}\email{takeda@na.nuap.nagoya-u.ac.jp}

\author[1]{\fnm{Shao-Liang} \sur{Zhang}}\email{zhang@na.nuap.nagoya-u.ac.jp}

\affil*[1]{\orgdiv{Department of Applied Physics, Graduate School of Engineering}, \orgname{Nagoya University}, \orgaddress{\street{Furo-cho, Chikusa-ku}, \city{Nagoya}, \postcode{464-8603}, \state{Aichi}, \country{Japan}}}

\abstract{This paper considers the computation of von Neumann entropy $S(A)=\operatorname{tr}(-A\log A)$ of a Hermitian positive semidefinite matrix $A$ with $\operatorname{tr}(A)=1$, which can be reduced to the computation of quadratic forms $\bm{b}^{\mathrm{H}}(-A\log A)\bm{b}$.
Recently, [F. Tatsuoka and T. Sogabe, JSIAM Lett., 17 (2025), pp.~97--100] proposed a method for computing $-A\log A$ based on an integral representation and the double exponential (DE) formula, together with an estimate of the quadrature error.
When applied to the computation of quadratic forms, this method requires solving tens to hundreds of shifted linear systems.
However, the existing error estimate does not account for the errors arising from approximate solutions of these linear systems.
The purpose of this paper is therefore to establish a method for controlling the total error, including both the quadrature error and the error arising from approximate solutions of the shifted linear systems.
To this end, we derive an upper bound on the latter error and give a stopping criterion that can be computed from the approximate solutions and their residuals.
Combining this criterion with the quadrature error estimate, we keep the total error below a prescribed tolerance.
Furthermore, applying this result to the sum of the diagonal entries, we control the error in $S(A)$.
Numerical experiments show that the proposed method computes the quadratic forms and $S(A)$ with errors within the prescribed tolerance.}



\maketitle

\section{Introduction}

We consider the computation of von Neumann entropy
\begin{equation}
  S(A) = -\sum_{i=1}^{n}\lambda_i\log\lambda_i = \operatorname{tr}(-A\log A)
  \label{eq:vne}
\end{equation}
of a density matrix $A \in \mathbb{C}^{n\times n}$, i.e., a Hermitian positive semidefinite matrix with $\operatorname{tr}(A)=1$, where $\operatorname{tr}$ denotes the trace, $\lambda_1,\ldots,\lambda_n$ are the eigenvalues of $A$, and $0\log 0 := 0$.
A density matrix describes the state of a quantum system, and $S(A)$ quantifies how mixed the state is~\cite{ref_vNE_1}.
Von Neumann entropy is used not only in quantum information but also in the analysis of graphs and networks~\cite{ref_vNE_2,vNE_Graph} and of turbulence~\cite{Yatomi2025}.

Computing $S(A)$ directly from~\eqref{eq:vne} requires all eigenvalues of $A$, which costs $O(n^3)$ operations and $O(n^2)$ memory in general, so this approach is difficult to apply when $n$ is large.
On the other hand, $S(A)$ can be written as
\begin{equation}
  S(A) = \sum_{i=1}^{n} \bm{e}_i^{\mathrm{H}}(-A\log A)\bm{e}_i
\end{equation}
using the standard basis vectors $\bm{e}_i$, where the superscript $\mathrm{H}$ denotes the conjugate transpose.
Hence the computation of $S(A)$ reduces to computing the quadratic form $\bm{b}^{\mathrm{H}}(-A\log A)\bm{b}$ for given vectors $\bm{b}$.
Quadratic forms are also required in stochastic methods such as Hutchinson's trace estimator~\cite{Hutchinson1990} and Hutch++~\cite{Meyer2021}.
Methods for computing $S(A)$ based on this idea include methods for large graphs~\cite{ref_vNE_3,ref_vNE_4} and a method that combines trace estimation with rational Krylov methods~\cite{Benzi2023}.
However, since the function $-x\log x$ is not analytic at $x=0$, polynomial Krylov methods may converge slowly~\cite{Benzi2023}.
For this reason, rational Krylov methods are used in~\cite{Benzi2023} when high accuracy is required; these methods, however, require solving linear systems sequentially.
In contrast, methods that apply numerical quadrature to an integral representation of $-A\log A$ are well suited to parallel computation, since the linear systems to be solved at the quadrature nodes are independent of each other~\cite{Tatsuoka2025}.

In this paper, we consider the method of~\cite{Tatsuoka2025}, which applies the double exponential (DE) formula~\cite{Takahasi1974} to an integral representation of $-A\log A$.
This method requires solving the shifted linear systems
\begin{equation}
  (t_k I + A)\bm{x}^{(k)} = \bm{b}, \qquad k = 1,\ldots,m,
\end{equation}
corresponding to the quadrature nodes.
These systems can be solved independently at each node; alternatively, since their coefficient matrices differ only by shifts, they can be solved simultaneously by Krylov subspace methods for shifted linear systems~\cite{Frommer2003,Krylov}.
For example, in~\cite{Kitajima2026}, the shifted linear systems arising in the computation of $\log(A)\bm{b}$ by the DE formula are solved by the shifted CG and shifted MINRES methods.

The method in~\cite{Tatsuoka2025} chooses the integration interval and the number of quadrature nodes so that the quadrature error for the matrix function $-A\log A$ is within a prescribed tolerance.
However, this error estimate does not account for the error arising from approximate solutions of the shifted linear systems, which is also contained in the computed quadratic form.

The purpose of this paper is therefore to establish a method for controlling the total error in computing the quadratic form $\bm{b}^{\mathrm{H}}(-A\log A)\bm{b}$, including both the quadrature error and the error arising from approximate solutions of the shifted linear systems.
First, we derive an upper bound on the error in the quadratic form caused by the approximate solutions of the shifted linear systems, and give a stopping criterion that can be computed from the approximate solutions and their residuals.
This bound applies to approximate solutions obtained by any solver.
Next, we combine this stopping criterion with the quadrature error estimate of~\cite{Tatsuoka2025} so that the total error in the quadratic form is within the prescribed tolerance.
Furthermore, applying this to the sum of the diagonal entries, we control both the absolute and the relative error in $S(A)$.
In addition, when we use the shifted CR method, the orthogonality of the CR residuals allows us to compute the value of the quadratic form and the error bound without storing the approximate solutions of the shifted linear systems.
This reduces both the cost per iteration and the memory requirement, as shown in Appendix~\ref{app:shifted_cr}.

The rest of this paper is organized as follows.
Section~\ref{sec:error} analyzes the error in computing the quadratic form and derives the stopping criterion.
Section~\ref{sec:experiments} demonstrates the effectiveness of the proposed method through numerical experiments.
Section~\ref{sec:conclusion} concludes the paper.
Appendix~\ref{app:allocation} discusses how to allocate the tolerance between the quadrature error and the linear-system error, and Appendix~\ref{app:shifted_cr} presents an algorithm specialized to the shifted CR method.

\section{Error analysis and control}
\label{sec:error}

Throughout this section, let $A \in \mathbb{C}^{n\times n}$ be a Hermitian positive semidefinite matrix with $\operatorname{tr}(A)=1$, and let $\lambda_1,\ldots,\lambda_n$ be its eigenvalues and $\lambda_{\max}$ its largest eigenvalue.
Since $A$ is positive semidefinite, $\lambda_i\ge 0$; moreover, $\sum_{i=1}^{n}\lambda_i=\operatorname{tr}(A)=1$ implies that all eigenvalues of $A$ lie in the interval $[0,1]$.
In particular, $I-A$ is Hermitian positive semidefinite, and $\lambda_{\max}>0$.
For the function $f(x) := -x\log x$ with $f(0) := 0$, the matrix function $f(A) = -A\log A$ is defined via the eigendecomposition of $A$~\cite{Higham}.

In what follows, we analyze the error in computing the quadratic form $\bm{b}^{\mathrm{H}}f(A)\bm{b}$ for a vector $\bm{b}\in\mathbb{C}^n$.
Since $S(A)$ can be written as the sum of the quadratic forms with $\bm{b}=\bm{e}_\ell$ ($\ell=1,\ldots,n$), its error is treated in Section~\ref{sec:entropy}.

\subsection{Approximation by numerical quadrature}
\label{sec:quadrature}

The matrix function $f(A)$ has the integral representation~\cite[Sec.~2]{Benzi2023}
\begin{equation}
  f(A) = A(I-A)\int_{0}^{\infty} \frac{1}{t+1}(tI+A)^{-1}\,\mathrm{d}t.
  \label{eq:integral}
\end{equation}
Following~\cite{Tatsuoka2025}, we discretize the integral in~\eqref{eq:integral} by the DE formula.
We apply the change of variables $t = \exp(\xi\sinh (u))$ with $\xi>0$, truncate the integration interval to a finite interval $[l,r]$, and apply the trapezoidal rule with step size $h=(r-l)/(m-1)$.
With the sample points $u_k = l+(k-1)h$, we define the quadrature nodes and weights for $k=1,\ldots,m$ by
\begin{equation}
  t_k := \exp(\xi\sinh (u_k)), \qquad
  w_k := c_k\, h\, \xi\cosh(u_k)\exp(\xi\sinh (u_k)),
  \label{eq:nodes_weights}
\end{equation}
where $c_1=c_m=1/2$ and $c_k=1$ otherwise.
Note that $t_k>0$ and $w_k>0$ for all $k$.
This yields the approximation
\begin{equation}
  f_m(A) := A(I-A)\sum_{k=1}^{m}\frac{w_k}{t_k+1}(t_kI+A)^{-1}
  \label{eq:fm}
\end{equation}
of $f(A)$.

The method in~\cite{Tatsuoka2025} gives an interval $[l,r]$ such that the error due to truncating the integration interval is at most half of a tolerance $\delta>0$, and chooses the number of nodes $m$ numerically so that the discretization error is within the tolerance.
In what follows, we determine $[l,r]$ and $m$ by this method and assume that $\|f(A)-f_m(A)\|_2 \le \delta$.

To compute the quadratic form $\bm{b}^{\mathrm{H}}f_m(A)\bm{b}$, we need to solve the $m$ shifted linear systems
\begin{equation}
  (t_kI+A)\bm{x}_k = \bm{b} \qquad (k=1,\ldots,m).
  \label{eq:shifted_systems}
\end{equation}
Since $t_k>0$, the eigenvalues $t_k+\lambda_i$ of $t_kI+A$ are positive, and hence each shifted linear system has a unique solution.
Let $\tilde{\bm{x}}_k$ be an approximate solution of~\eqref{eq:shifted_systems}.
Then the value actually computed is
\begin{equation}
  \tilde{q}_m := \sum_{k=1}^{m}\frac{w_k}{t_k+1}\,\bm{b}^{\mathrm{H}}A(I-A)\tilde{\bm{x}}_k.
  \label{eq:qm_tilde}
\end{equation}

\subsection{Error decomposition}
\label{sec:decomposition}

By the triangle inequality, the error of the computed value $\tilde{q}_m$ can be decomposed as
\begin{equation}
  \left|\bm{b}^{\mathrm{H}}f(A)\bm{b} - \tilde{q}_m\right|
  \le
  \underbrace{\left|\bm{b}^{\mathrm{H}}\bigl(f(A)-f_m(A)\bigr)\bm{b}\right|}_{\text{quadrature error}}
  +
  \underbrace{\left|\bm{b}^{\mathrm{H}}f_m(A)\bm{b} - \tilde{q}_m\right|}_{\text{linear-system error}}.
  \label{eq:decomposition}
\end{equation}
The second term on the right-hand side is mainly caused by using approximate solutions of the shifted linear systems; we refer to it as the linear-system error.
To keep the total error below a tolerance $\epsilon$, we bound each of the two terms on the right-hand side by $\epsilon/2$.
A generalization of this allocation of the tolerance is discussed in Appendix~\ref{app:allocation}.

The quadrature error satisfies
\begin{equation*}
  \left|\bm{b}^{\mathrm{H}}\bigl(f(A)-f_m(A)\bigr)\bm{b}\right|
  \le \|\bm{b}\|_2^2\,\|f(A)-f_m(A)\|_2
\end{equation*}
and is therefore at most $\epsilon/2$ if we set $\delta = \epsilon/(2\|\bm{b}\|_2^2)$.
It remains to bound the linear-system error by $\epsilon/2$.

We split the linear-system error into contributions from the individual nodes.
The value of the integrand at the $k$th node is $\bm{b}^{\mathrm{H}}A(I-A)(t_kI+A)^{-1}\bm{b}/(t_k+1)$, and computing it with the approximate solution $\tilde{\bm{x}}_k$ gives $\bm{b}^{\mathrm{H}}A(I-A)\tilde{\bm{x}}_k/(t_k+1)$.
We therefore define the error at the $k$th node caused by the approximate solution (multiplied by $t_k+1$) as
\begin{equation}
  E_k := \left|\bm{b}^{\mathrm{H}}A(I-A)(t_kI+A)^{-1}\bm{b} - \bm{b}^{\mathrm{H}}A(I-A)\tilde{\bm{x}}_k\right|.
  \label{eq:Ek}
\end{equation}
From~\eqref{eq:fm}, \eqref{eq:qm_tilde}, the triangle inequality, and $w_k>0$, $t_k>0$, we have
\begin{equation*}
  \left|\bm{b}^{\mathrm{H}}f_m(A)\bm{b} - \tilde{q}_m\right|
  \le \sum_{k=1}^{m}\frac{w_k}{t_k+1}E_k.
\end{equation*}
Hence, to bound the linear-system error by $\epsilon/2$, it suffices that
\begin{equation}
  E_k \le \frac{\epsilon\,(t_k+1)}{2mw_k}
  \label{eq:target}
\end{equation}
holds for each $k=1,\ldots,m$.
However, $E_k$ cannot be computed directly, since it involves the exact solution $(t_kI+A)^{-1}\bm{b}$.
In the next subsection, we bound $E_k$ from above using the residual of the approximate solution.

\subsection{Upper bound on the linear-system error}
\label{sec:bound}

In this subsection, we omit the subscript $k$.
Let $t>0$, let $\tilde{\bm{x}}\in\mathbb{C}^n$ be an approximate solution of the shifted linear system $(tI+A)\bm{x}=\bm{b}$, and let
\begin{equation*}
  \bm{r} := \bm{b}-(tI+A)\tilde{\bm{x}}
\end{equation*}
be its residual.
As in~\eqref{eq:Ek}, we define
\begin{equation}
  E := \left|\bm{b}^{\mathrm{H}}A(I-A)(tI+A)^{-1}\bm{b} - \bm{b}^{\mathrm{H}}A(I-A)\tilde{\bm{x}}\right|.
  \label{eq:E}
\end{equation}
Setting $t=t_k$ and $\tilde{\bm{x}}=\tilde{\bm{x}}_k$ gives $E=E_k$.

The matrices $A$, $I-A$, and $(tI+A)^{-1}$ are Hermitian positive semidefinite and commute with each other since they are rational functions of $A$.
Therefore, their product
\begin{equation}
  M := A(I-A)(tI+A)^{-1}
  \label{eq:M}
\end{equation}
is also Hermitian positive semidefinite.
Using $A(I-A)=M(tI+A)$, we can write $E$ as
\begin{equation}
  E = \left|\bm{b}^{\mathrm{H}}M\bm{b} - \bm{b}^{\mathrm{H}}M(tI+A)\tilde{\bm{x}}\right|
    = \left|\bm{b}^{\mathrm{H}}M\bm{r}\right|.
  \label{eq:E_identity}
\end{equation}
The following theorem gives an upper bound on $E$.

\begin{theorem}\label{thm:bound}
Using the approximate solution $\tilde{\bm{x}}$ and its residual $\bm{r}$, define
\begin{equation}
  U := \frac{\bm{r}^{\mathrm{H}}(I-A)\bm{r}}{1+t/\lambda_{\max}} + \left|\tilde{\bm{x}}^{\mathrm{H}}A(I-A)\bm{r}\right|.
  \label{eq:U}
\end{equation}
Then $E\le U$.
\end{theorem}

\begin{proof}
We substitute $\bm{b}=\bm{r}+(tI+A)\tilde{\bm{x}}$ into~\eqref{eq:E_identity}.
Since $t$ is real and $A$ is Hermitian, we have $\bm{b}^{\mathrm{H}}=\bm{r}^{\mathrm{H}}+\tilde{\bm{x}}^{\mathrm{H}}(tI+A)$.
Noting that $(tI+A)M=A(I-A)$, we obtain
\begin{equation*}
  E = \left|\bm{r}^{\mathrm{H}}M\bm{r} + \tilde{\bm{x}}^{\mathrm{H}}A(I-A)\bm{r}\right|.
\end{equation*}
Since $M$ is positive semidefinite, $\bm{r}^{\mathrm{H}}M\bm{r}\ge 0$, and the triangle inequality gives
\begin{equation}
  E \le \bm{r}^{\mathrm{H}}M\bm{r} + \left|\tilde{\bm{x}}^{\mathrm{H}}A(I-A)\bm{r}\right|.
  \label{eq:bound_proof1}
\end{equation}
We next bound the first term on the right-hand side.
Let $A=V\Lambda V^{\mathrm{H}}$ be the eigendecomposition of $A$, where $V$ is unitary and $\Lambda=\mathrm{diag}(\lambda_1,\ldots,\lambda_n)$, and define
$(I-A)^{1/2} := V\,\mathrm{diag}\bigl(\sqrt{1-\lambda_1},\ldots,\sqrt{1-\lambda_n}\bigr)V^{\mathrm{H}}$.
This is a Hermitian positive semidefinite matrix satisfying $\bigl((I-A)^{1/2}\bigr)^2=I-A$, and it commutes with $A$ and $(tI+A)^{-1}$.
Setting $\bm{y} := (I-A)^{1/2}\bm{r}$, we have
\begin{equation*}
  \bm{r}^{\mathrm{H}}M\bm{r}
  = \bm{y}^{\mathrm{H}}A(tI+A)^{-1}\bm{y}
  \le \left\|A(tI+A)^{-1}\right\|_2\|\bm{y}\|_2^2.
\end{equation*}
Here, $A(tI+A)^{-1}$ is Hermitian and its eigenvalues $\lambda_i/(\lambda_i+t)$ are increasing in $\lambda_i\ge 0$, so that
$\left\|A(tI+A)^{-1}\right\|_2 = \lambda_{\max}/(\lambda_{\max}+t) = 1/(1+t/\lambda_{\max})$.
Moreover, since $\|\bm{y}\|_2^2=\bm{r}^{\mathrm{H}}(I-A)\bm{r}$, we obtain
\begin{equation}
  \bm{r}^{\mathrm{H}}M\bm{r} \le \frac{\bm{r}^{\mathrm{H}}(I-A)\bm{r}}{1+t/\lambda_{\max}}.
  \label{eq:bound_proof2}
\end{equation}
Substituting this into~\eqref{eq:bound_proof1} yields $E\le U$.
\end{proof}

The bound $U$ does not involve the exact solution $(tI+A)^{-1}\bm{b}$ and can be computed from the approximate solution $\tilde{\bm{x}}$ and the residual $\bm{r}$ alone.
Moreover, since Theorem~\ref{thm:bound} does not depend on how the approximate solution is obtained, it applies to any solver that provides an approximate solution and its residual.

The following proposition shows that the gap between $U$ and $E$ is bounded by a quantity quadratic in the residual.

\begin{proposition}\label{prop:gap}
Under the notation of Theorem~\ref{thm:bound},
\begin{equation}
  E \le U \le E + \frac{2\,\bm{r}^{\mathrm{H}}(I-A)\bm{r}}{1+t/\lambda_{\max}}.
  \label{eq:gap}
\end{equation}
\end{proposition}

\begin{proof}
The left inequality is Theorem~\ref{thm:bound} itself, so we prove the right one.
Since $\tilde{\bm{x}}=(tI+A)^{-1}(\bm{b}-\bm{r})$, we have
\begin{equation*}
  \tilde{\bm{x}}^{\mathrm{H}}A(I-A)\bm{r} = (\bm{b}-\bm{r})^{\mathrm{H}}M\bm{r} = \bm{b}^{\mathrm{H}}M\bm{r} - \bm{r}^{\mathrm{H}}M\bm{r}.
\end{equation*}
By the triangle inequality, \eqref{eq:E_identity}, and~\eqref{eq:bound_proof2}, we obtain
\begin{equation*}
  \left|\tilde{\bm{x}}^{\mathrm{H}}A(I-A)\bm{r}\right|
  \le \left|\bm{b}^{\mathrm{H}}M\bm{r}\right| + \bm{r}^{\mathrm{H}}M\bm{r}
  \le E + \frac{\bm{r}^{\mathrm{H}}(I-A)\bm{r}}{1+t/\lambda_{\max}}.
\end{equation*}
Substituting this into the definition~\eqref{eq:U} of $U$ yields the right inequality.
\end{proof}

Since $\bm{r}^{\mathrm{H}}(I-A)\bm{r}\le\|\bm{r}\|_2^2$, Proposition~\ref{prop:gap} implies $0\le U-E = O(\|\bm{r}\|_2^2)$.
Hence $U$ approaches $E$ as the residual decreases.

\begin{figure}[htbp]
  \centering
  \includegraphics[width=\textwidth]{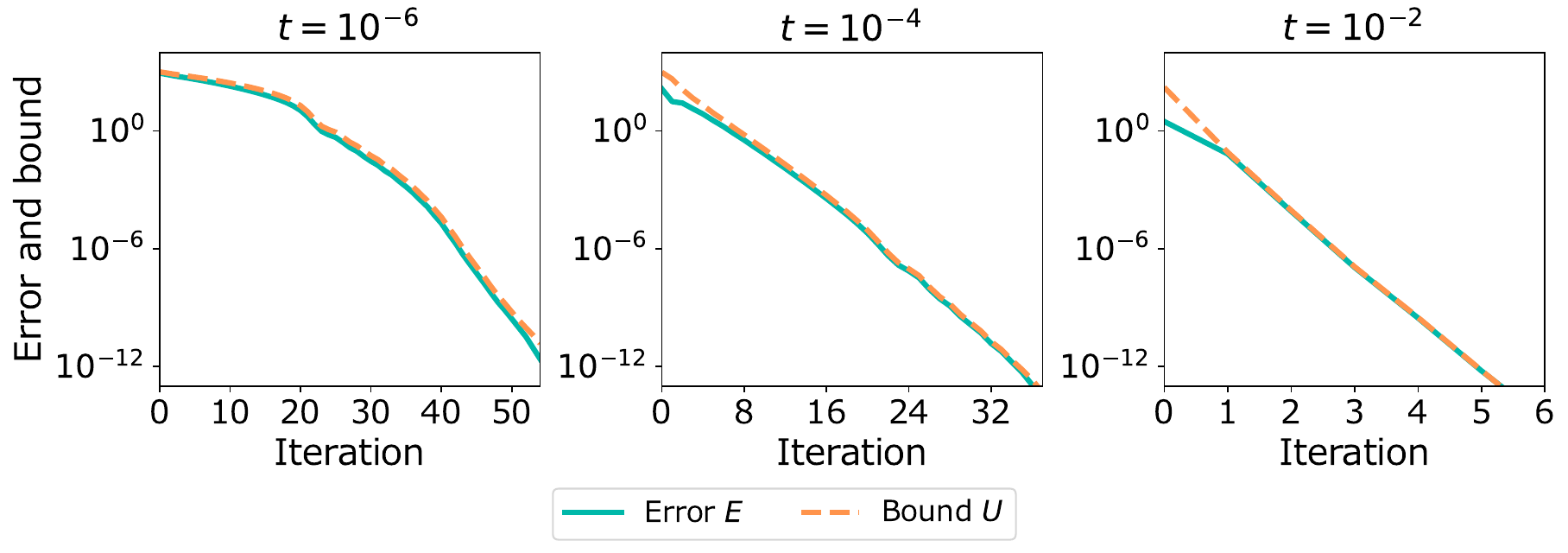}
  \caption{The error $E$ and the upper bound $U$ of Theorem~\ref{thm:bound} at each iteration of the CR method for $t = 10^{-6}, 10^{-4}, 10^{-2}$ (from left to right). The exact values required to compute $E$ were obtained by eigendecomposition.}
  \label{fig:bound}
\end{figure}

We illustrate this behavior with a numerical example.
Let $A \in \mathbb{R}^{1024\times1024}$ be the two-dimensional Laplacian matrix obtained by the five-point central difference scheme and normalized so that $\operatorname{tr}(A)=1$, and let $\bm{b} = [1,\ldots,1]^\top$.
We solve the shifted linear system $(tI+A)\bm{x}=\bm{b}$ by the CR method~\cite[Alg.~3.3]{Krylov} and plot $E$ and $U$ at each iteration in Figure~\ref{fig:bound}.
For every shift $t$, $U$ bounds $E$ from above throughout the iterations.
Although $U$ and $E$ differ in the early iterations, they nearly coincide as the iterations proceed.

\subsection{Stopping criterion}
\label{sec:criterion}

Theorem~\ref{thm:bound} yields a stopping criterion for the shifted linear system at each node.

\begin{corollary}\label{cor:criterion}
Let $\tilde{\bm{x}}_k$ be an approximate solution of the $k$th shifted linear system~\eqref{eq:shifted_systems}, let $\bm{r}_k := \bm{b}-(t_kI+A)\tilde{\bm{x}}_k$ be its residual, and define
\begin{equation}
  U_k := \frac{\bm{r}_k^{\mathrm{H}}(I-A)\bm{r}_k}{1+t_k/\lambda_{\max}} + \left|\tilde{\bm{x}}_k^{\mathrm{H}}A(I-A)\bm{r}_k\right|.
  \label{eq:Uk}
\end{equation}
If
\begin{equation}
  U_k \le \frac{\epsilon\,(t_k+1)}{2mw_k}
  \label{eq:criterion}
\end{equation}
holds for all $k=1,\ldots,m$, where $t_k$ and $w_k$ are given by~\eqref{eq:nodes_weights}, then $\left|\bm{b}^{\mathrm{H}}f_m(A)\bm{b}-\tilde{q}_m\right| \le \epsilon/2$.
\end{corollary}

\begin{proof}
Applying Theorem~\ref{thm:bound} with $t=t_k$ and $\tilde{\bm{x}}=\tilde{\bm{x}}_k$ gives $E_k\le U_k$.
Hence~\eqref{eq:criterion} implies~\eqref{eq:target}, and the conclusion follows from the argument in Section~\ref{sec:decomposition}.
\end{proof}

By Corollary~\ref{cor:criterion}, the iteration for each shifted linear system can be terminated once $U_k$ falls below $\epsilon(t_k+1)/(2mw_k)$.
If the quadrature error is bounded by $\epsilon/2$, then by~\eqref{eq:decomposition} the total error satisfies
\begin{equation*}
  \left|\bm{b}^{\mathrm{H}}f(A)\bm{b}-\tilde{q}_m\right| \le \epsilon.
\end{equation*}

The bound $U_k$ involves $\lambda_{\max}$, which is generally unknown.
Since $U_k$ is increasing in $\lambda_{\max}$, Corollary~\ref{cor:criterion} remains valid when $\lambda_{\max}$ is replaced by any upper bound on it, such as $1$ or $\|A\|_{\mathrm{F}}$.

Evaluating the bound $U_k$ in the stopping criterion~\eqref{eq:criterion} requires storing the approximate solution of each shifted linear system.
However, when we use the shifted CR method, the orthogonality of the CR residuals allows us to compute the value of the quadratic form and the bound $U_k$ without storing the approximate solutions.
This also reduces the computation time, as shown in Appendix~\ref{app:shifted_cr}.

\subsection{Application to von Neumann entropy}
\label{sec:entropy}

\subsubsection{Computation via the sum of the diagonal entries}
Using the standard basis vectors $\bm{e}_\ell$ ($\ell=1,\ldots,n$), $S(A)$ can be written as
\begin{equation}
  S(A) = \sum_{\ell=1}^{n}\bm{e}_\ell^{\mathrm{H}}f(A)\bm{e}_\ell.
  \label{eq:trace_diag}
\end{equation}
Let $\tilde{q}_m^{(\ell)}$ denote the value obtained by computing each quadratic form on the right-hand side with $\bm{b}=\bm{e}_\ell$ by the method of this section.
Then the triangle inequality gives
\begin{equation*}
  \left|S(A)-\sum_{\ell=1}^{n}\tilde{q}_m^{(\ell)}\right|
  \le \sum_{\ell=1}^{n}\left|\bm{e}_\ell^{\mathrm{H}}f(A)\bm{e}_\ell-\tilde{q}_m^{(\ell)}\right|.
\end{equation*}
Hence, to compute $S(A)$ within a tolerance $\epsilon$, it suffices to compute each quadratic form within a tolerance $\epsilon/n$.
That is, we bound the quadrature error by $\delta=\epsilon/(2n)$ and use the stopping criterion
\begin{equation}
  U_k \le \frac{\epsilon\,(t_k+1)}{2nmw_k} \qquad (k=1,\ldots,m)
  \label{eq:criterion_trace}
\end{equation}
at each node.
Since this threshold does not depend on $\ell$, the same nodes $t_k$ and weights $w_k$ can be used for all diagonal entries.

\subsubsection{Control of the relative error}
To compute $S(A)$ within a relative tolerance $\epsilon_{\mathrm{rel}}$, we determine the tolerance $\epsilon$ from a lower bound on $S(A)$.
Since $\log$ is concave, $\lambda_i\ge 0$, and $\sum_{i=1}^{n}\lambda_i=1$, Jensen's inequality~\cite{Jensen1906} gives
\begin{equation}
  S(A) = \sum_{i=1}^{n}\lambda_i(-\log(\lambda_i))
  \ge -\log\left(\sum_{i=1}^{n}\lambda_i^2\right)
  = -\log(\|A\|_{\mathrm{F}}^2),
  \label{eq:entropy_lower}
\end{equation}
where the terms with $\lambda_i=0$ are excluded from the sum.
Moreover, $\|A\|_{\mathrm{F}}^2=\sum_i\lambda_i^2\le\lambda_{\max}\sum_i\lambda_i=\lambda_{\max}\le 1$, and
$\|A\|_{\mathrm{F}}^2=1$ holds only when $A$ has a single eigenvalue equal to $1$ and all other eigenvalues equal to $0$.
In this case $S(A)=0$, and the relative error is undefined.
We therefore assume $\|A\|_{\mathrm{F}}^2<1$.
Then the right-hand side of~\eqref{eq:entropy_lower} is positive, and setting the tolerance to
\begin{equation}
  \epsilon = -\epsilon_{\mathrm{rel}}\log (\|A\|_{\mathrm{F}}^2)
  \label{eq:relative_tol}
\end{equation}
gives $\epsilon \le \epsilon_{\mathrm{rel}}\,S(A)$ by~\eqref{eq:entropy_lower}.
Hence, if $S(A)$ is computed within the tolerance $\epsilon$ as described above, then
\begin{equation*}
  \left|S(A)-\sum_{\ell=1}^{n}\tilde{q}_m^{(\ell)}\right| \le \epsilon \le \epsilon_{\mathrm{rel}}\,S(A),
\end{equation*}
so that the relative error is at most $\epsilon_{\mathrm{rel}}$.
Note that $\|A\|_{\mathrm{F}}^2$ can be computed as the sum of the squared absolute values of the nonzero entries of $A$, without computing its eigenvalues.

\section{Numerical experiments}
\label{sec:experiments}

In this section, we compute the quadratic form $\bm{b}^{\mathrm{H}}f(A)\bm{b}$ and von Neumann entropy $S(A)$ using the stopping criterion derived in Section~\ref{sec:error}, and confirm that the errors are within the prescribed tolerance.

\subsection{Experimental setup}
\label{sec:exp_setting}

The experiments in Sections~\ref{sec:exp_various} and~\ref{sec:exp_stop} were carried out in Python~3.13 with NumPy and SciPy.
The experiments in Section~\ref{sec:exp_large} were implemented in Fortran~95 and compiled with gfortran~13.3.0 with the optimization option \texttt{-O3}.
All experiments were performed on an Intel Core i5-1235U CPU (1.30~GHz) with 32~GB of memory running Ubuntu~24.04 LTS (WSL2 on Windows~11), using IEEE double-precision floating-point arithmetic.

The tolerance was set to $\epsilon = 10^{-3}, 10^{-6}, 10^{-9}$.
As described in Section~\ref{sec:decomposition}, the tolerance for the quadrature error was set to $\delta = \epsilon/(2\|\bm{b}\|_2^2)$, and the DE parameter $\xi$ and the number of nodes $m$ were determined following~\cite{Tatsuoka2025}.
The shifted linear systems~\eqref{eq:shifted_systems} were solved by the shifted CR method~\cite[Alg.~4.2]{Krylov}, and the iteration for each system was terminated by the stopping criterion of Corollary~\ref{cor:criterion}.
For $\lambda_{\max}$ in the stopping criterion, we used the value obtained from the eigendecomposition (in Section~\ref{sec:exp_large}, from the analytically known eigenvalues).
In what follows, the number of iterations refers to the iteration at which the last shifted linear system satisfies the stopping criterion.

\subsection{Accuracy for various matrices}
\label{sec:exp_various}

In this subsection, we constructed density matrices from matrices in the SuiteSparse Matrix Collection~\cite{Davis2011} and computed the quadratic form $\bm{b}^{\mathrm{H}}f(A)\bm{b}$.
The density matrices were constructed as in~\cite{Benzi2023}.
That is, we set all nonzero entries of each matrix to $1$ and removed the diagonal entries to obtain an adjacency matrix, computed the graph Laplacian $L = D - W$ of its largest connected component, and set $A = L/\operatorname{tr}(L)$.
Here, $W$ is the adjacency matrix and $D$ is the diagonal matrix of vertex degrees.
The resulting $A$ is Hermitian positive semidefinite with $\operatorname{tr}(A)=1$ and has $0$ as an eigenvalue.

The right-hand side vector was $\bm{b} = \tilde{\bm{b}} - (\bm{1}^{\top}\tilde{\bm{b}}/n)\bm{1}$, obtained by removing the null-space component of $A$ from the vector $\tilde{\bm{b}}$ whose entries alternate between $1$ and $-1$.
Here, $\bm{1}$ denotes the vector of all ones.
The reference values were computed as $\sum_{j} f(\lambda_j)\,|\bm{v}_j^{\mathrm{H}}\bm{b}|^2$ using the eigendecomposition $A = V\Lambda V^{\mathrm{H}}$.

Table~\ref{tab:matrices} lists the matrices used.
Here, $\lambda_{\min}(A)$ denotes the smallest nonzero eigenvalue of $A$, and $\kappa(A) := \lambda_{\max}(A)/\lambda_{\min}(A)$.

\begin{table}[htbp]
  \centering
  \caption{Matrices used in Section~\ref{sec:exp_various}. $n$ is the size of the largest connected component, and $\mathrm{nnz}$ is the number of nonzero entries of $A$.}
  \label{tab:matrices}
  \begin{tabular}{lrrc}
    \hline
    Matrix & $n$ & $\mathrm{nnz}$ & $\kappa(A)$ \\
    \hline
    Erdos971  &    429 &   3,053 & $7.79 \times 10^{2}$ \\
    bcsstk26  &  1,922 &  30,336 & $8.93 \times 10^{2}$ \\
    lshp2233  &  2,233 &  15,337 & $1.69 \times 10^{3}$ \\
    bcsstk16  &  4,810 & 290,304 & $9.32 \times 10^{2}$ \\
    bcsstk18  & 11,066 & 148,026 & $3.65 \times 10^{3}$ \\
    crystk02  & 13,965 & 968,583 & $5.56 \times 10^{2}$ \\
    \hline
  \end{tabular}
\end{table}

Table~\ref{tab:various} shows the results.
For all matrices and all tolerances $\epsilon$, the absolute error is below $\epsilon$, as guaranteed by the proposed stopping criterion.
The number of iterations increases as $\epsilon$ decreases, and tends to be larger for matrices with larger $\kappa(A)$.

\begin{table}[htbp]
  \centering
  \caption{Absolute errors and numbers of iterations for computing $\bm{b}^{\mathrm{H}}f(A)\bm{b}$.}
  \label{tab:various}
  \begin{tabular}{lcccccc}
    \toprule
    & \multicolumn{2}{c}{$\epsilon = 10^{-3}$} & \multicolumn{2}{c}{$\epsilon = 10^{-6}$} & \multicolumn{2}{c}{$\epsilon = 10^{-9}$} \\
    \cmidrule(lr){2-3} \cmidrule(lr){4-5} \cmidrule(lr){6-7}
    Matrix & Error & Iter. & Error & Iter. & Error & Iter. \\
    \midrule
    Erdos971 & $2.66 \times 10^{-4}$ & 19 & $2.29 \times 10^{-7}$ & 53 & $2.35 \times 10^{-10}$ &  87 \\
    bcsstk26 & $1.84 \times 10^{-4}$ & 10 & $1.81 \times 10^{-7}$ & 20 & $1.63 \times 10^{-10}$ &  51 \\
    lshp2233 & $2.45 \times 10^{-4}$ &  4 & $1.87 \times 10^{-7}$ & 20 & $1.45 \times 10^{-10}$ &  53 \\
    bcsstk16 & $1.36 \times 10^{-4}$ &  4 & $2.30 \times 10^{-7}$ &  8 & $2.57 \times 10^{-10}$ &  32 \\
    bcsstk18 & $9.95 \times 10^{-5}$ & 18 & $1.27 \times 10^{-7}$ & 57 & $1.18 \times 10^{-10}$ & 122 \\
    crystk02 & $6.86 \times 10^{-5}$ &  3 & $8.90 \times 10^{-8}$ &  6 & $1.11 \times 10^{-10}$ &  19 \\
    \bottomrule
  \end{tabular}
\end{table}

\subsection{Iteration counts at each node}
\label{sec:exp_stop}

In this subsection, we compare the following two stopping rules:
\begin{itemize}
  \item Stopping by $U_k$ (proposed): the iteration for the $k$th system is stopped once $U_k$ in~\eqref{eq:Uk} falls below the right-hand side of the stopping criterion~\eqref{eq:criterion}.
  \item Stopping by $E_k$: the iteration for the $k$th system is stopped once $E_k$ in~\eqref{eq:Ek} falls below the right-hand side of~\eqref{eq:criterion}.
\end{itemize}
For each rule, we call the number of iterations performed for the $k$th system until it is stopped the iteration count at the $k$th node.
Stopping by $E_k$ cannot be used in practice because it requires the exact solution of each shifted linear system, but it gives the ideal iteration counts for the same threshold.
Since both rules use the same threshold, the iteration counts differ only because of the gap between $U_k$ and $E_k$.
The exact values $\bm{b}^{\mathrm{H}}A(I-A)(t_kI+A)^{-1}\bm{b}$ required for $E_k$ were computed by eigendecomposition.
We used bcsstk16 from Table~\ref{tab:matrices} with $\epsilon = 10^{-9}$.

\begin{figure}[htbp]
  \centering
  \includegraphics[width=0.6\textwidth]{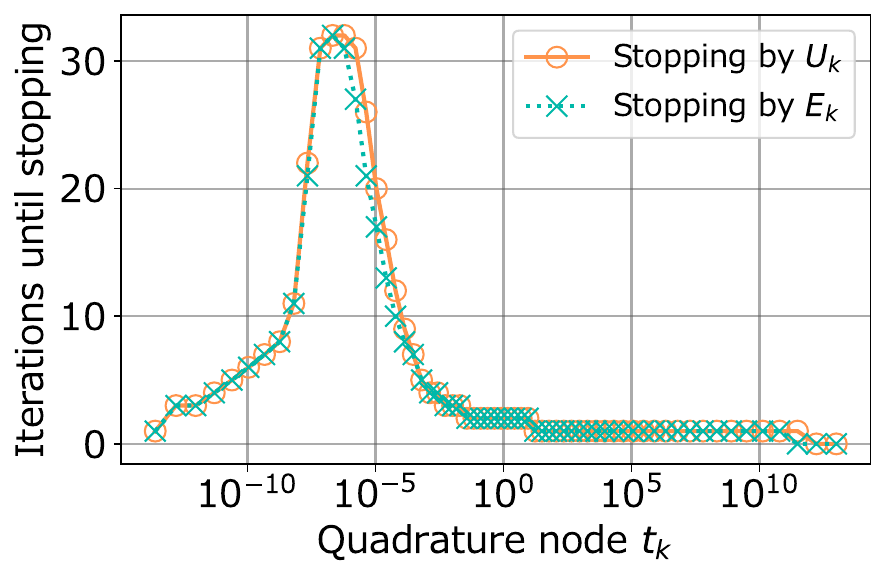}
  \caption{Iteration counts at each node $t_k$ for the density matrix constructed from bcsstk16 ($\epsilon = 10^{-9}$).}
  \label{fig:stop_iter}
\end{figure}

Figure~\ref{fig:stop_iter} shows the iteration counts at each node $t_k$.
At some nodes, particularly those away from the peak, stopping by $U_k$ requires more iterations than stopping by $E_k$, because $U_k$ overestimates $E_k$.
However, the maximum iteration count over all nodes was $32$ for both rules.
Since the shifted CR method performs one matrix-vector product per iteration for all shifted linear systems and continues until the last system is stopped, the number of matrix-vector products is the same for both rules.

Moreover, the iteration count peaks around $t_k \approx 10^{-7}$ and decreases for both smaller and larger $t_k$.
For large $t_k$, the condition number of $t_kI+A$ is close to $1$, so the residual decreases rapidly.
For small $t_k$, the condition number approaches $\kappa(A)$.
However, the DE weights $w_k$ at these nodes are small, so their errors contribute little to the total error.
Since the threshold $\epsilon(t_k+1)/(2mw_k)$ in~\eqref{eq:criterion} is large when $w_k$ is small, the iteration stops within a few iterations at these nodes.

\subsection{Computation for a large matrix}
\label{sec:exp_large}

In this subsection, we used the two-dimensional Laplacian matrix obtained by the five-point central difference scheme ($n = 400^2 = 160{,}000$) and normalized so that $\operatorname{tr}(A)=1$.
For a matrix of this size, storing it as a dense matrix alone requires about $200$~GB of memory, so computing $\bm{b}^{\mathrm{H}}f(A)\bm{b}$ or $S(A)$ by eigendecomposition is difficult in our computing environment.
On the other hand, since the eigenvalues and eigenvectors of the two-dimensional Laplacian matrix are known analytically, accurate reference values can be computed.
This matrix is positive definite with $\kappa(A) \approx 6.52 \times 10^{4}$.
The right-hand side vector was $\bm{b} = [1, \ldots, 1]^{\top}$.
As described in Section~\ref{sec:entropy}, $S(A)$ was computed as the sum of all diagonal entries, each computed with tolerance $\epsilon/n$.

\begin{figure}[htbp]
  \centering
  \begin{minipage}[b]{0.48\textwidth}
    \centering
    \includegraphics[width=0.8\textwidth]{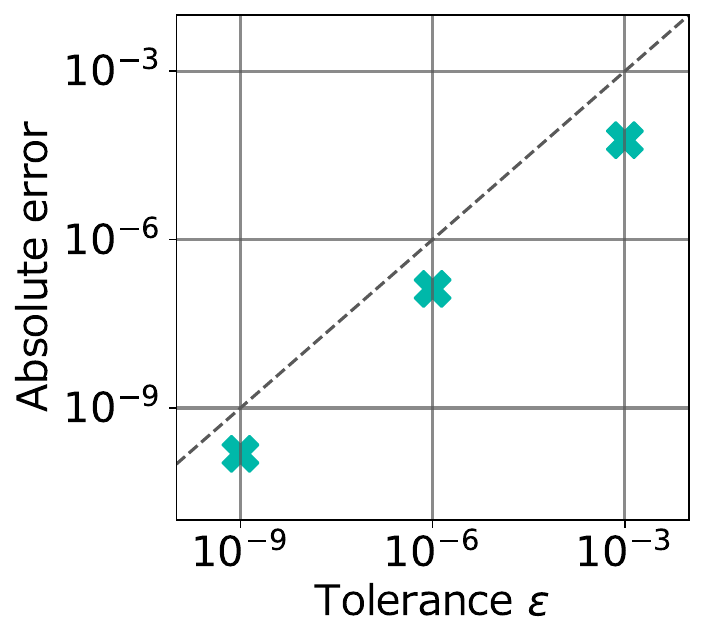}\\
    (a) $\bm{b}^{\mathrm{H}}f(A)\bm{b}$
  \end{minipage}
  \hfill
  \begin{minipage}[b]{0.48\textwidth}
    \centering
    \includegraphics[width=0.8\textwidth]{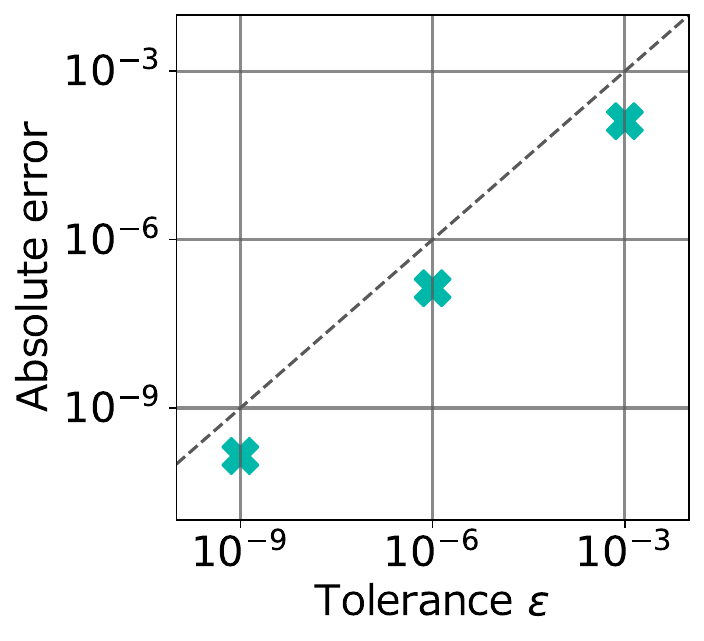}\\
    (b) $S(A)$
  \end{minipage}
  \caption{Absolute errors for the two-dimensional Laplacian matrix ($n = 160{,}000$). The horizontal axis shows the tolerance $\epsilon$ and the vertical axis the absolute error; the dashed line indicates where the absolute error equals $\epsilon$.}
  \label{fig:large}
\end{figure}

Figure~\ref{fig:large} shows the results.
For both $\bm{b}^{\mathrm{H}}f(A)\bm{b}$ and $S(A)$, the absolute error is below $\epsilon$ for all tolerances.
This confirms that the proposed stopping criterion is effective even for large matrices for which eigendecomposition is difficult.
Moreover, since the proposed method requires only matrix-vector products with $A$ and memory for a few vectors per shifted linear system, it can be applied to even larger sparse matrices.

\section{Conclusions}
\label{sec:conclusion}

In this paper, we proposed a method for computing von Neumann entropy $S(A)$ of a density matrix $A$ within a prescribed tolerance.
When the quadratic form of $-A\log A$ is approximated by the DE formula, the computed result contains both the quadrature error and the error in solving the shifted linear systems.
We derived an upper bound on the error in the quadratic form caused by the approximate solutions of the shifted linear systems, and gave a stopping criterion that can be computed from the approximate solutions and their residuals.
Since this bound does not depend on how the approximate solutions are obtained, it applies to approximate solutions obtained by any solver.
Moreover, the gap between the bound and the true error is bounded by a quantity quadratic in the residual, so the bound approaches the true error as the residual decreases.
By combining this stopping criterion with the quadrature error estimate, we controlled the error in the quadratic form.
Applying this result to the sum of the diagonal entries, we also controlled the error in $S(A)$.
We further showed that, when the shifted CR method is used, the quadratic form and the bound can be computed without storing the approximate solutions of the shifted linear systems.
Numerical experiments on density matrices constructed from graph Laplacians and on a large two-dimensional Laplacian matrix confirmed that the errors of the proposed method are within the prescribed tolerance.
In addition, the maximum iteration count over all nodes with the proposed criterion coincided with that obtained by stopping based on the true error.

Several issues remain for future work.
First, the stopping criterion involves the largest eigenvalue $\lambda_{\max}$ of $A$.
Although its exact value was used in our experiments, $\lambda_{\max}$ is generally unknown.
Simple upper bounds such as $\|A\|_{\mathrm{F}}$ can be used instead, but they may considerably overestimate $\lambda_{\max}$.
A method for obtaining a tight upper bound on $\lambda_{\max}$ at low cost is therefore needed.
Second, computing $S(A)$ as the sum of the diagonal entries requires $n$ quadratic forms.
When the proposed method is combined with stochastic trace estimators such as Hutchinson's method~\cite{Hutchinson1990} and Hutch++~\cite{Meyer2021}, the statistical error must be controlled together with the errors treated in this paper.
Third, although our analysis is based on the integral representation of $-A\log A$, a similar approach may be applicable to other matrix functions that have integral representations.

\backmatter

\bmhead{Acknowledgements}
This work was supported by JSPS KAKENHI Grant Numbers JP25K24742, JP25K03124, and JP26K17033.

\bmhead{Author contribution}
MO conceived the research, developed the method, implemented the algorithms, performed the numerical experiments, and wrote the original draft. TS, KT, and SLZ supervised the research. All authors reviewed and edited the manuscript, and approved the submission of the manuscript.

\bmhead{Data availability}
The test matrices used in Section~\ref{sec:exp_various} are available from the SuiteSparse Matrix Collection~\cite{Davis2011}. The two-dimensional Laplacian matrix used in Section~\ref{sec:exp_large} can be generated as described in the text.
The code used in this study is available from the corresponding author on reasonable request.

\section*{Declarations}

\bmhead{Competing interests}
The authors declare no competing interests.

\begin{appendices}
\renewcommand{\theHequation}{app.\theequation}
\renewcommand{\theHfigure}{app.\thefigure}
\renewcommand{\theHtable}{app.\thetable}

\section{Allocation of the tolerance}
\label{app:allocation}

In Section~\ref{sec:decomposition}, the tolerance $\epsilon$ was divided equally between the quadrature error and the linear-system error, and each was bounded by $\epsilon/2$.
However, this allocation can be chosen arbitrarily, and the computational cost depends on it.
In this appendix, we numerically investigate how the computational cost changes with the allocation.

\subsection{Generalized allocation}

Let $\theta\in(0,1)$ be the allocation ratio, and control the two terms on the right-hand side of~\eqref{eq:decomposition} so that
\begin{equation}
  \left|\bm{b}^{\mathrm{H}}\bigl(f(A)-f_m(A)\bigr)\bm{b}\right| \le \theta\epsilon,
  \qquad
  \left|\bm{b}^{\mathrm{H}}f_m(A)\bm{b}-\tilde{q}_m\right| \le (1-\theta)\epsilon.
  \label{eq:app_theta_split}
\end{equation}
Then the total error is at most $\epsilon$, and $\theta=1/2$ corresponds to the setting of Section~\ref{sec:decomposition}.
The first inequality in~\eqref{eq:app_theta_split} holds if the tolerance for the quadrature error is set to $\delta=\theta\epsilon/\|\bm{b}\|_2^2$.
By the same argument as in Corollary~\ref{cor:criterion}, the second inequality holds if the stopping criterion at each node is set to
\begin{equation}
  U_k \le \frac{(1-\theta)\,\epsilon\,(t_k+1)}{mw_k} \qquad (k=1,\ldots,m).
  \label{eq:app_theta_criterion}
\end{equation}

The choice of $\theta$ involves the following trade-off.
A smaller $\theta$ gives a smaller tolerance $\delta=\theta\epsilon/\|\bm{b}\|_2^2$ for the quadrature error, so more quadrature nodes are needed.
As a result, more shifted linear systems must be updated per iteration, which increases the cost per iteration.
On the other hand, the right-hand side of the stopping criterion~\eqref{eq:app_theta_criterion} becomes larger, so each shifted linear system stops in fewer iterations.
Conversely, a larger $\theta$ reduces $m$ but increases the number of iterations, since the tolerance $(1-\theta)\epsilon$ for the linear-system error becomes smaller.

\subsection{Numerical experiments}

\begin{figure}[htbp]
  \centering
  \includegraphics[width=0.85\textwidth]{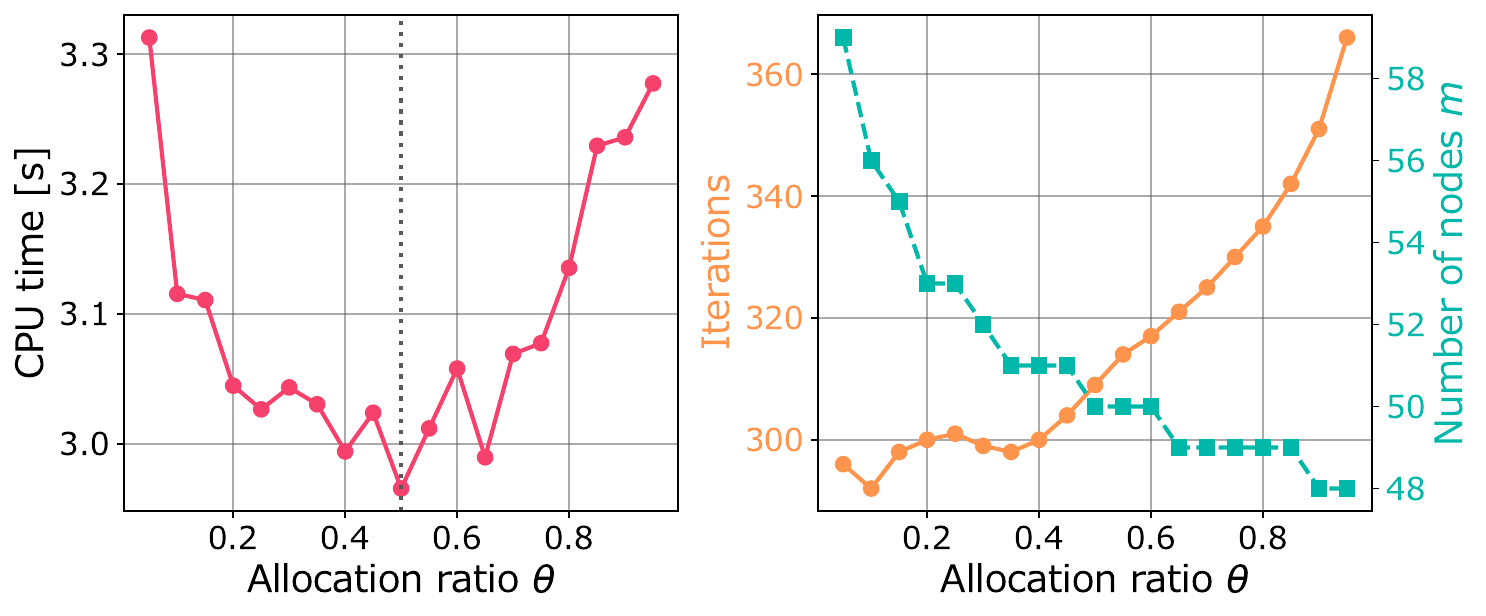}
  \caption{Computation time (left) and the number of iterations and the number of nodes $m$ (right) versus the allocation ratio $\theta$ for the two-dimensional Laplacian matrix ($n=160{,}000$) with $\epsilon=10^{-6}$. The dotted line in the left panel indicates $\theta=0.5$.}
  \label{fig:app_theta}
\end{figure}

The test matrix and the right-hand side vector were the same as in Section~\ref{sec:exp_large}.
We set $\epsilon=10^{-6}$ and computed $\bm{b}^{\mathrm{H}}f(A)\bm{b}$ for $\theta=0.05,0.10,\ldots,0.95$.
In this experiment, we used an implementation that stores the approximate solution vector of each shifted linear system and evaluates the bound by~\eqref{eq:Uk}.
The computation time was measured as CPU time, and the median of $10$ runs for each $\theta$ is reported.
The results are shown in Figure~\ref{fig:app_theta}.

The right panel of Figure~\ref{fig:app_theta} shows the number of nodes $m$ and the number of iterations.
As $\theta$ increases from $0.05$ to $0.95$, $m$ decreases from $59$ to $48$, while the number of iterations increases from $296$ to $366$.
This confirms the trade-off described above.
In particular, the number of iterations increases more rapidly as $\theta$ approaches $1$.
This is presumably because the tolerance $(1-\theta)\epsilon$ for the linear-system error approaches $0$ as $\theta\to1$.

The left panel of Figure~\ref{fig:app_theta} shows that the computation time is U-shaped in $\theta$, with a minimum of $2.97$ seconds at $\theta=0.5$.
However, the variation near the minimum is mild: for $\theta$ between $0.25$ and $0.65$, the computation time is within about $3\%$ of the minimum.
In contrast, the computation time is $3.31$ seconds at $\theta=0.05$ and $3.28$ seconds at $\theta=0.95$, about $12\%$ and $11\%$ larger than the minimum, respectively.
For small $\theta$, the computation time increases because $m$ increases while the number of iterations hardly decreases.
For large $\theta$, the computation time increases because the effect of the increased number of iterations outweighs that of the reduced number of nodes.

These results show that the computation time depends on the allocation of the tolerance, and that the equal allocation $\theta=1/2$ used in this paper is one reasonable choice.
The optimal allocation is likely to be problem-dependent.
For example, it may depend on the relative costs of the matrix-vector product and the updates of the shifted linear systems in each iteration.
Note that, for the algorithm in Appendix~\ref{app:shifted_cr}, the cost per iteration hardly depends on $m$, so the optimal $\theta$ may differ from that observed here.

\section{An algorithm specialized to the shifted CR method}
\label{app:shifted_cr}

The bound $U_k$ in the stopping criterion~\eqref{eq:criterion} involves the approximate solution of each shifted linear system.
Evaluating it directly therefore requires storing the approximate solutions and search directions of all shifted linear systems, that is, $2m$ vectors.
It also requires $O(mn)$ operations per iteration.
In this appendix, we show that when the shifted linear systems~\eqref{eq:shifted_systems} are solved by the shifted CR method, the value of the quadratic form and the bound $U_k$ can be computed without storing the approximate solution vectors.
This reduces both the memory and the number of operations per iteration associated with the shifted linear systems to $O(m)$.

In what follows, we write the inner product of vectors $\bm{x},\bm{y}\in\mathbb{C}^n$ as $(\bm{x},\bm{y}) := \bm{x}^{\mathrm{H}}\bm{y}$, and denote the iteration number by the subscript $i$ and the shift index by the superscript $(k)$.

\subsection{The shifted CR method}
\label{app:shifted_cr_method}

In the shifted CR method, the seed system $A\bm{x}=\bm{b}$ is solved by the CR method with the initial guess $\bm{x}_0=\bm{0}$, and its coefficients are used to update the approximate solutions of the shifted linear systems $(t_kI+A)\bm{x}^{(k)}=\bm{b}$.
Let $\bm{r}_i$ and $\bm{p}_i$ be the residual and the search direction of the seed system, and let $\alpha_i$ and $\beta_i$ be the coefficients of the CR method.
The approximate solutions of the shifted linear systems are updated so that their residuals are collinear with the residual of the seed system, that is,
\begin{equation}
  \bm{b}-(t_kI+A)\tilde{\bm{x}}_i^{(k)} = \frac{1}{\pi_i^{(k)}}\bm{r}_i
  \label{eq:app_collinear}
\end{equation}
for some real number $\pi_i^{(k)}$.
Since the CR residuals satisfy recurrences of the same form as those of the CG method, $\pi_i^{(k)}$ satisfies the same three-term recurrence as in the shifted CG method~\cite[Eq.~(4.14)]{Krylov}:
\begin{equation}
  \pi_{i+1}^{(k)} = \left(1+\frac{\beta_{i-1}}{\alpha_{i-1}}\alpha_i+\alpha_i t_k\right)\pi_i^{(k)} - \frac{\beta_{i-1}}{\alpha_{i-1}}\alpha_i\,\pi_{i-1}^{(k)},
  \qquad \pi_0^{(k)}=\pi_{-1}^{(k)}=1.
  \label{eq:app_pi}
\end{equation}
The coefficients for the shifted linear systems are then given by
\begin{equation}
  \alpha_i^{(k)} = \frac{\pi_i^{(k)}}{\pi_{i+1}^{(k)}}\alpha_i, \qquad
  \beta_{i-1}^{(k)} = \left(\frac{\pi_{i-1}^{(k)}}{\pi_i^{(k)}}\right)^2\beta_{i-1}.
  \label{eq:app_alpha_beta}
\end{equation}
The approximate solutions and search directions are updated by
\begin{equation}
  \bm{p}_i^{(k)} = \frac{1}{\pi_i^{(k)}}\bm{r}_i + \beta_{i-1}^{(k)}\bm{p}_{i-1}^{(k)}, \qquad
  \tilde{\bm{x}}_{i+1}^{(k)} = \tilde{\bm{x}}_i^{(k)} + \alpha_i^{(k)}\bm{p}_i^{(k)},
  \label{eq:app_update}
\end{equation}
where $\beta_{-1}=0$, $\alpha_{-1}=1$, and $\tilde{\bm{x}}_0^{(k)}=\bm{p}_{-1}^{(k)}=\bm{0}$.
Since $t_k$, $\alpha_i$, and $\beta_i$ are real, $\pi_i^{(k)}$ is also real by~\eqref{eq:app_pi}.

In our setting, $A$ is positive semidefinite and may be singular.
Nevertheless, each shifted linear system is nonsingular since $t_k>0$.
The coefficients $\alpha_i=(\bm{r}_i,A\bm{r}_i)/(A\bm{p}_i,A\bm{p}_i)$ and $\beta_i=(\bm{r}_{i+1},A\bm{r}_{i+1})/(\bm{r}_i,A\bm{r}_i)$ of the CR method involve only inner products with $A\bm{r}_i$ and $A\bm{p}_i$.
Hence the CR method does not break down as long as $A\bm{r}_i\neq\bm{0}$, even if $A$ is singular.
Furthermore, the approximate solutions appear in the quadratic form $\bm{b}^{\mathrm{H}}A(I-A)\tilde{\bm{x}}_i^{(k)}$ and in the bound $U_k$ only after multiplication by $A$.
Their components in the null space of $A$ therefore do not affect these quantities.
Thus, the shifted CR method can be applied even if $A$ is singular.

\subsection{Simplification of the bound}
\label{app:simplified_bound}

By~\eqref{eq:app_collinear}, the bound $U_k$ at the $i$th iteration can be written as
\begin{equation}
  U_i^{(k)} = \frac{1}{\bigl(\pi_i^{(k)}\bigr)^2}\,\frac{(\bm{r}_i,\bm{r}_i)-(\bm{r}_i,A\bm{r}_i)}{1+t_k/\lambda_{\max}}
  + \frac{1}{\bigl|\pi_i^{(k)}\bigr|}\left|\bigl(\tilde{\bm{x}}_i^{(k)},A(I-A)\bm{r}_i\bigr)\right|.
  \label{eq:app_Uik}
\end{equation}
The first term can be computed from inner products of the seed system alone, whereas the second term involves an inner product with the approximate solution of the shifted linear system.
For this inner product, the following holds.

\begin{proposition}\label{prop:app_identity}
Assume that there are no rounding errors.
Let $A$ be Hermitian positive semidefinite, and assume that the CR method for the seed system does not break down up to the $i$th iteration.
Then, for $i\ge 1$,
\begin{equation}
  \bigl(\tilde{\bm{x}}_i^{(k)},A(I-A)\bm{r}_i\bigr) = \frac{(\bm{r}_i,A\bm{r}_i)}{\pi_i^{(k)}}
  \qquad (k=1,\ldots,m).
  \label{eq:app_identity}
\end{equation}
\end{proposition}

\begin{proof}
The CR residual satisfies $\bm{r}_i\perp A\mathcal{K}_i(A,\bm{b})$~\cite[Sec.~3.1.2]{Krylov}, and this property holds even if $A$ is singular.
Since $A$ is Hermitian, $(\bm{v},A\bm{r}_i)=(A\bm{v},\bm{r}_i)=0$ for any $\bm{v}\in\mathcal{K}_i(A,\bm{b})$.
Since the initial guess is the zero vector and Krylov subspaces are shift-invariant, $\tilde{\bm{x}}_i^{(k)}\in\mathcal{K}_i(A,\bm{b})$.
Moreover, $\bm{b}\in\mathcal{K}_i(A,\bm{b})$ for $i\ge 1$.
Hence
\begin{equation}
  \bigl(\tilde{\bm{x}}_i^{(k)},A\bm{r}_i\bigr)=0, \qquad (\bm{b},A\bm{r}_i)=0.
  \label{eq:app_orth}
\end{equation}
Next, by~\eqref{eq:app_collinear},
\begin{equation*}
  A\tilde{\bm{x}}_i^{(k)} = \bm{b}-\frac{1}{\pi_i^{(k)}}\bm{r}_i - t_k\tilde{\bm{x}}_i^{(k)}.
\end{equation*}
Since $t_k$ and $\pi_i^{(k)}$ are real, \eqref{eq:app_orth} gives
\begin{equation*}
  \bigl(\tilde{\bm{x}}_i^{(k)},A^2\bm{r}_i\bigr)
  = \bigl(A\tilde{\bm{x}}_i^{(k)},A\bm{r}_i\bigr)
  = (\bm{b},A\bm{r}_i)-\frac{1}{\pi_i^{(k)}}(\bm{r}_i,A\bm{r}_i)-t_k\bigl(\tilde{\bm{x}}_i^{(k)},A\bm{r}_i\bigr)
  = -\frac{(\bm{r}_i,A\bm{r}_i)}{\pi_i^{(k)}}.
\end{equation*}
Combining this with the first equation in~\eqref{eq:app_orth}, we obtain
$\bigl(\tilde{\bm{x}}_i^{(k)},A(I-A)\bm{r}_i\bigr) = \bigl(\tilde{\bm{x}}_i^{(k)},A\bm{r}_i\bigr) - \bigl(\tilde{\bm{x}}_i^{(k)},A^2\bm{r}_i\bigr) = (\bm{r}_i,A\bm{r}_i)/\pi_i^{(k)}$.
\end{proof}

The orthogonality used in Proposition~\ref{prop:app_identity} is with respect to the matrix $A$ of the seed system, not the coefficient matrix $t_kI+A$ of the shifted linear system.
Although the approximate solutions of the shifted linear systems do not have the residual-minimizing property with respect to $t_kI+A$, they inherit the orthogonality with respect to $A$ because their residuals are collinear with that of the seed system.
For $i=0$, the second equation in~\eqref{eq:app_orth} does not hold since $\bm{b}\notin\mathcal{K}_0(A,\bm{b})=\{\bm{0}\}$; however, the second term in~\eqref{eq:app_Uik} is $0$ since $\tilde{\bm{x}}_0^{(k)}=\bm{0}$.

Substituting Proposition~\ref{prop:app_identity} into~\eqref{eq:app_Uik} and using $1-1/(1+t_k/\lambda_{\max}) = 1/(1+\lambda_{\max}/t_k)$, we obtain
\begin{equation}
  U_i^{(k)} =
  \begin{cases}
    \dfrac{(\bm{r}_0,\bm{r}_0)-(\bm{r}_0,A\bm{r}_0)}{1+t_k/\lambda_{\max}} & (i=0), \\[4mm]
    \dfrac{1}{\bigl(\pi_i^{(k)}\bigr)^2}
    \left(\dfrac{(\bm{r}_i,\bm{r}_i)}{1+t_k/\lambda_{\max}} + \dfrac{(\bm{r}_i,A\bm{r}_i)}{1+\lambda_{\max}/t_k}\right) & (i\ge 1).
  \end{cases}
  \label{eq:app_bound}
\end{equation}
The bound~\eqref{eq:app_bound} can be computed from the inner products $(\bm{r}_i,\bm{r}_i)$ and $(\bm{r}_i,A\bm{r}_i)$ of the seed system and $\pi_i^{(k)}$ alone; it requires neither inner products with vectors of the shifted linear systems nor $A^2\bm{r}_i$.

\subsection{Recurrence for the value of the quadratic form}
\label{app:value}

Let $\bm{c} := A(I-A)\bm{b}$ and define
\begin{equation*}
  \chi_i^{(k)} := \bigl(\bm{c},\tilde{\bm{x}}_i^{(k)}\bigr), \qquad
  \varphi_i^{(k)} := \bigl(\bm{c},\bm{p}_i^{(k)}\bigr), \qquad
  \gamma_i := (\bm{c},\bm{r}_i).
\end{equation*}
Since $A(I-A)$ is Hermitian, $\chi_i^{(k)} = \bm{b}^{\mathrm{H}}A(I-A)\tilde{\bm{x}}_i^{(k)}$.
Taking the inner products of the updates~\eqref{eq:app_update} with $\bm{c}$ gives
\begin{equation}
  \varphi_i^{(k)} = \frac{\gamma_i}{\pi_i^{(k)}} + \beta_{i-1}^{(k)}\varphi_{i-1}^{(k)}, \qquad
  \chi_{i+1}^{(k)} = \chi_i^{(k)} + \alpha_i^{(k)}\varphi_i^{(k)},
  \label{eq:app_value}
\end{equation}
with initial values $\chi_0^{(k)}=0$ and $\varphi_{-1}^{(k)}=0$.
The recurrences~\eqref{eq:app_value} follow only from the linearity of the updates and do not use the orthogonality in Proposition~\ref{prop:app_identity}.
The same approach, updating only inner products with the approximate solutions instead of the solutions themselves, is also used in the shifted Krylov subspace library K$\omega$~\cite{Hoshi2021} and in the shifted MINRES method for computing $\log(A)\bm{b}$~\cite{Kitajima2026}.
The vector $\bm{c}$ can be computed with two matrix-vector products before the iteration starts, and $\gamma_i$ with one inner product per iteration.
If the $k$th shifted linear system satisfies the stopping criterion at the $i$th iteration, we set $\chi^{(k)} := \chi_i^{(k)}$; then the value~\eqref{eq:qm_tilde} is obtained as
\begin{equation*}
  \tilde{q}_m = \sum_{k=1}^{m}\frac{w_k}{t_k+1}\chi^{(k)}.
\end{equation*}

\subsection{Algorithm}
\label{app:algorithm}

The resulting algorithm is summarized in Algorithm~\ref{alg:app_scalar}.
In the CR method, $A\bm{p}_i$ can be updated by the recurrence $A\bm{p}_i = A\bm{r}_i+\beta_{i-1}A\bm{p}_{i-1}$, so only one matrix-vector product, $A\bm{r}_{i+1}$, is required per iteration.

\begin{algorithm}[htbp]
  \caption{Shifted CR method without storing the approximate solution vectors}
  \label{alg:app_scalar}
  \begin{algorithmic}[1]
    \State \textbf{Input:} $A$, $\bm{b}$, $\epsilon$, $t_1,\ldots,t_m$, $w_1,\ldots,w_m$, $\lambda_{\max}$
    \State \textbf{Output:} $\tilde{q}_m$
    \State $\bm{r}_0=\bm{b}$, compute $A\bm{r}_0$, $\bm{c}=A(\bm{r}_0-A\bm{r}_0)$
    \State $\bm{p}_{-1}=A\bm{p}_{-1}=\bm{0}$, $\beta_{-1}=0$, $\alpha_{-1}=1$
    \State $\chi_0^{(k)}=\varphi_{-1}^{(k)}=0$, $\pi_0^{(k)}=\pi_{-1}^{(k)}=1$, $\beta_{-1}^{(k)}=0$ \quad $(k=1,\ldots,m)$
    \State $\mathcal{S}=\{1,\ldots,m\}$ \Comment{indices of shifts not yet converged}
    \For{$i=0,1,2,\ldots$ until $\mathcal{S}=\varnothing$}
      \State $\gamma_i=(\bm{c},\bm{r}_i)$
      \State $\bm{p}_i=\bm{r}_i+\beta_{i-1}\bm{p}_{i-1}$, \ $A\bm{p}_i=A\bm{r}_i+\beta_{i-1}A\bm{p}_{i-1}$
      \State $\alpha_i=(\bm{r}_i,A\bm{r}_i)/(A\bm{p}_i,A\bm{p}_i)$
      \For{$k\in\mathcal{S}$}
        \If{$i=0$}
          \State $U_i^{(k)}=\dfrac{(\bm{r}_0,\bm{r}_0)-(\bm{r}_0,A\bm{r}_0)}{1+t_k/\lambda_{\max}}$ \Comment{Eq.~\eqref{eq:app_bound}}
        \Else
          \State $U_i^{(k)}=\dfrac{1}{(\pi_i^{(k)})^2}\left(\dfrac{(\bm{r}_i,\bm{r}_i)}{1+t_k/\lambda_{\max}}+\dfrac{(\bm{r}_i,A\bm{r}_i)}{1+\lambda_{\max}/t_k}\right)$ \Comment{Eq.~\eqref{eq:app_bound}}
        \EndIf
        \If{$U_i^{(k)}\le\epsilon(t_k+1)/(2mw_k)$} \Comment{Eq.~\eqref{eq:criterion}}
          \State $\chi^{(k)}=\chi_i^{(k)}$, \ $\mathcal{S}\gets\mathcal{S}\setminus\{k\}$
        \Else
          \State $\pi_{i+1}^{(k)}=\left(1+\dfrac{\beta_{i-1}}{\alpha_{i-1}}\alpha_i+\alpha_it_k\right)\pi_i^{(k)}-\dfrac{\beta_{i-1}}{\alpha_{i-1}}\alpha_i\,\pi_{i-1}^{(k)}$
          \State $\alpha_i^{(k)}=\left(\pi_i^{(k)}/\pi_{i+1}^{(k)}\right)\alpha_i$, \ $\beta_{i-1}^{(k)}=\left(\pi_{i-1}^{(k)}/\pi_i^{(k)}\right)^2\beta_{i-1}$
          \State $\varphi_i^{(k)}=\gamma_i/\pi_i^{(k)}+\beta_{i-1}^{(k)}\varphi_{i-1}^{(k)}$
          \State $\chi_{i+1}^{(k)}=\chi_i^{(k)}+\alpha_i^{(k)}\varphi_i^{(k)}$
        \EndIf
      \EndFor
      \State $\bm{r}_{i+1}=\bm{r}_i-\alpha_iA\bm{p}_i$
      \State Compute $A\bm{r}_{i+1}$ \Comment{matrix-vector product}
      \State $\beta_i=(\bm{r}_{i+1},A\bm{r}_{i+1})/(\bm{r}_i,A\bm{r}_i)$
    \EndFor
    \State $\tilde{q}_m=\sum_{k=1}^{m}w_k\chi^{(k)}/(t_k+1)$
  \end{algorithmic}
\end{algorithm}

The only vectors stored in Algorithm~\ref{alg:app_scalar} are $\bm{r}_i$, $A\bm{r}_i$, $\bm{p}_i$, and $A\bm{p}_i$ of the seed system and $\bm{c}$.
An implementation that stores the approximate solutions and search directions of the shifted linear systems and evaluates the bound by~\eqref{eq:app_Uik} requires $2m$ vectors and $O(mn)$ operations per iteration.
In contrast, Algorithm~\ref{alg:app_scalar} reduces both the memory and the number of operations per iteration associated with the shifted linear systems to $O(m)$.

\subsection{Effect of rounding errors and numerical experiments}
\label{app:rounding}

Proposition~\ref{prop:app_identity} relies on the orthogonality of the CR residuals, which holds in exact arithmetic.
In the presence of rounding errors, this orthogonality is gradually lost, so it is not strictly guaranteed that~\eqref{eq:app_bound} is an upper bound for the actually computed approximate solutions.
We therefore compared Algorithm~\ref{alg:app_scalar} numerically with an implementation that stores the approximate solution vectors and evaluates the bound by~\eqref{eq:app_Uik} (hereafter referred to as the vector version).

The test matrix and the right-hand side vector were the same as in Section~\ref{sec:exp_large}, and $\bm{b}^{\mathrm{H}}f(A)\bm{b}$ was computed for $\epsilon=10^{-3},10^{-6},10^{-9}$.
The computation time was measured as CPU time, and the median of $10$ runs for each setting is reported.
The results are shown in Table~\ref{tab:app_scalar}.

\begin{table}[h]
  \centering
  \caption{Comparison of the vector version and Algorithm~\ref{alg:app_scalar} for the two-dimensional Laplacian matrix ($n=160{,}000$).}
  \label{tab:app_scalar}
  \begin{tabular}{cccccc}
    \toprule
    $\epsilon$ & $m$ & Method & Iterations & Absolute error & Time [s] \\
    \midrule
    $10^{-3}$ & 30 & Vector version &  95 & $8.76\times10^{-5}$  & 0.757 \\
              &    & Algorithm~\ref{alg:app_scalar} &  95 & $8.76\times10^{-5}$  & 0.316 \\
    \midrule
    $10^{-6}$ & 50 & Vector version & 309 & $1.99\times10^{-7}$  & 3.548 \\
              &    & Algorithm~\ref{alg:app_scalar} & 309 & $1.99\times10^{-7}$  & 0.995 \\
    \midrule
    $10^{-9}$ & 76 & Vector version & 457 & $2.47\times10^{-10}$ & 8.012 \\
              &    & Algorithm~\ref{alg:app_scalar} & 457 & $2.47\times10^{-10}$ & 1.457 \\
    \bottomrule
  \end{tabular}
\end{table}

Table~\ref{tab:app_scalar} shows that, for all tolerances, the two implementations require the same number of iterations and the absolute errors are below the tolerance.
Furthermore, the iteration counts coincided at all nodes, and the computed values differed by at most $10^{-15}$.
The maximum relative differences in the bound were $7.3\times10^{-9}$, $8.7\times10^{-9}$, and $3.0\times10^{-6}$ for $\epsilon=10^{-3},10^{-6},10^{-9}$, respectively.
Thus, within these experiments, the loss of orthogonality due to rounding errors did not affect the stopping decisions.
Meanwhile, Algorithm~\ref{alg:app_scalar} reduced the computation time by factors of about $2.4$, $3.6$, and $5.5$, respectively.
The speedup is larger for larger $m$ presumably because Algorithm~\ref{alg:app_scalar} eliminates the $O(mn)$ operations for updating the shifted linear systems, so that the cost per iteration hardly depends on $m$.

\end{appendices}

\bibliography{references}

\end{document}